\documentclass[11pt,letterpaper]{amsart}
\newcommand{\altfigure}[2]{\leavevmode\pdfliteral direct {/Figure << /Alt (#1) /ActualText (#1) >> BDC}#2\pdfliteral direct {EMC}}
\usepackage[T1]{fontenc}
\usepackage{lmodern,amssymb,mathtools}
\usepackage[expansion=false]{microtype}
\usepackage[hidelinks]{hyperref}
\hypersetup{pdfauthor={Armen Edigarian},
pdftitle={On the extension of proper holomorphic mappings between domains with real-analytic boundaries}}
\usepackage{tikz}
\newtheorem*{theorem}{Theorem}
\newtheorem*{proposition}{Proposition}

\newcommand{\diam}{\operatorname{diam}}
\newtheorem{lemma}{Lemma}[section]
\newcommand{\C}{\mathbb C}
\newcommand{\D}{\Delta}
\newcommand{\re}{\operatorname{Re}}

\newcommand{\dd}{\delta}
\newcommand{\dg}{\delta'}
\numberwithin{equation}{section}
\title[Proper holomorphic mappings]{On the extension of proper holomorphic mappings between domains with real-analytic boundaries}
\author{Armen Edigarian}
\address{Faculty of Mathematics and Computer Science, Jagiellonian University,
Prof. St. {\L}ojasiewicza 6, 30-348 Krak\'ow, Poland}
\email{armen.edigarian@uj.edu.pl}

\urladdr{\href{https://orcid.org/0000-0003-1789-1287}{0000-0003-1789-1287}}
\date{}
\begin{document}
\begin{abstract}
Let $f:D\to D'$ be a proper holomorphic mapping between bounded
domains in $\C^n$ with real-analytic boundaries. We prove that $f$
extends holomorphically to a neighborhood of $\overline D$.
The essential step is a comparison of the distances of $z$ and
$f(z)$ to the respective boundaries, valid without any assumption
of pseudoconvexity.
\end{abstract}
\maketitle

\section{Introduction}

In their address at the Berlin Congress, Diederich and
Pinchuk~\cite{ICM} formulated a conjecture on the extension of
proper holomorphic mappings across real-analytic boundaries.
The purpose of this paper is to prove the conjecture for bounded
domains.

\begin{theorem}
Let $D,D'\Subset\C^n$ be domains with smooth real-analytic
boundaries and let $f:D\to D'$ be a proper holomorphic mapping.
Then $f$ extends holomorphically to a neighborhood of $\overline D$.
\end{theorem}

For pseudoconvex domains the theorem was proved by Diederich and
Forn{\ae}ss~\cite{DFext} and by Baouendi and Rothschild~\cite{BR}.
In dimension two the assumption of pseudoconvexity was removed
by Diederich and Pinchuk~\cite{DP2}. In arbitrary dimension
Shafikov~\cite{Sh} proved the theorem when $\partial D'$ is
real algebraic.

In the geometric form of the reflection principle one first
extends the graph of $f$ as an analytic set and then proves
that the resulting correspondence is single-valued. For the
second assertion see, in particular, Pinchuk and
Shafikov~\cite[Theorem~2]{PS}. As they point out
\cite[pp.~4335--4336]{PS}, the difficulty in higher dimensions is
to obtain the correspondence in the first place without assuming
boundary regularity of the mapping. By the reflection theorem of
Diederich and Pinchuk~\cite{DP}, in the form stated in
\cite[Theorem~8.1(b)]{Survey}, it suffices that $f$ extend
continuously to $\overline D$. Our task is therefore to prove
this continuity.

We follow the method of estimating the differential of $f$ by
comparing the distances to the boundaries, as in Range~\cite[\S3]{Range}
and Diederich and Forn{\ae}ss~\cite{DF79}. For the earlier work
of Henkin, Margulis, Pinchuk and Vormoor see
Forstneri\v c~\cite[pp.~301--303]{Forst}.
Denote by $\dd$ and $\dg$ the distances to $\partial D$ and
$\partial D'$, respectively. In the pseudoconvex case one has
\[
                 \dg(f(z))\le C\dd(z)^\alpha
\]
for some $\alpha>0$. To obtain this inequality Range
\cite[Lemma~3.1]{Range} takes a negative plurisubharmonic
exhaustion $u$ of $D$ furnished by Diederich and
Forn{\ae}ss~\cite{DF77} and applies the Hopf lemma to
\[
                 z'\longmapsto\max_{f(w)=z'}u(w).
\]
Thus one is led to look for a preimage near $\partial D$.
We retain this feature of Range's argument. In the absence of
a plurisubharmonic exhaustion we use the continuity principle
on a part of the inverse correspondence.

Let $z'=f(z)$ and consider a small circle about $z'$ in the
complex normal direction. On a fixed arc the distance to
$\partial D'$ increases by a factor greater than one. Suppose that all
preimages over this arc which belong to a certain neighborhood
of $z$ have distance at least $m$ from $\partial D$. We show
that the germ of $f$ at $z$ can then be continued to a ball
of radius $cm$, with a uniform bound. It follows that
$m\dg(z')\le C\dd(z)$. Iteration gives the following estimate,
for which real analyticity is unnecessary.

\begin{proposition}
Let $D,D'\Subset\C^n$ be domains with $C^1$ boundaries and
$f:D\to D'$ a proper holomorphic mapping. There are constants
$c,C>0$ and $0<d_*<1$ such that
\begin{equation}\label{distance}
 \dg(f(z))\le C\exp\left(-c\sqrt{\log\frac1{\dd(z)}}\right)
\end{equation}
whenever $z\in D$ and $\dd(z)<d_*$.
\end{proposition}

There is a second difficulty in applying the argument of
\cite{DF79}. In the presence of pseudoconcave boundary points
one cannot expect a lower estimate for the Kobayashi metric
of $D'$ tending to infinity in all directions at the boundary.
However, by~\eqref{distance} the image of the whole ball
$B(z,\dd(z)/2)$ lies close to $\partial D'$. It therefore
suffices to estimate analytic discs subject to this additional
restriction. For real-analytic boundaries this follows from
D'Angelo's results on orders of contact and the {\L}ojasiewicz
inequality.

\section{Continuation along the fibers}

In this section and the next we assume only the hypotheses of
the proposition, in any dimension $n\ge1$.
Let $S'\subset D'$ be the set of critical values of $f$.
By the proper mapping theorem and the structure theorem for
finite holomorphic mappings, $f(D)=D'$, $S'$ is a proper analytic
subset of $D'$ and $f$ is an $N$-sheeted covering over
$D'\setminus S'$ (see~\cite[pp.~297--298]{Forst} and~\cite{GR}).
We write $\D$ for the unit disc. The letters $c,C$ denote
positive constants which may change from one occurrence to the next.

Fix $z'=f(z)\notin S'$ and put $s=\dg(z')$. We first observe
that, given $r>0$, there is an $h>0$, independent of $z$ and
$z'$, and a polydisc $U$ about $z$ contained in $B(z,r)$ such that
\begin{equation}\label{sep}
     \partial U\cap f^{-1}(\overline B(z',hs))=\varnothing.
\end{equation}
Indeed, consider the characteristic polynomials of the coordinate
functions
\[
 P_j(w',T)=\prod_{f(w)=w'}(T-w_j),\qquad j=1,\ldots,n,
\]
where the points are counted with multiplicity. Their coefficients
are bounded and holomorphic on $D'$ by symmetry off $S'$
and removability across $S'$ (cf.~\cite{GR}). Thus, if
$|f(w)-z'|\le hs$, $h<1/2$, Cauchy's inequalities give
\[
 \prod_{f(\xi)=z'}|w_j-\xi_j|
 =|P_j(z',w_j)-P_j(f(w),w_j)|\le Ch .
\]
For each $j$ choose a radius between $r/(2\sqrt n)$ and
$r/\sqrt n$ at distance at least $r/(8N\sqrt n)$ from each
of the $N$ numbers $|\xi_j-z_j|$, $f(\xi)=z'$. The intervals to be
excluded have total length less than that of the interval of
choice. On the boundary of the resulting polydisc at least
one of the products is bounded below by $(r/(8N\sqrt n))^N$.
This proves~\eqref{sep} for $h$ sufficiently small, depending
only on $r$, $D$ and the degree of $f$. The polydisc $U$ may
extend outside $D$, since only its intersection with the fibers
of $f$ will be used.

\begin{lemma}\label{continuation}
Let $z\in U\cap D$, where $U$ is open, and let $z'=f(z)\notin S'$.
Suppose that $\psi$ is holomorphic on a neighborhood of
$\overline\D$ with values in $D'$ and that
\[
 \psi(0)=z',\quad \psi(\partial\D)\cap S'=\varnothing,\quad
 \partial U\cap f^{-1}(\psi(\overline\D))=\varnothing .
\]
Set $E_\zeta=U\cap f^{-1}(\psi(\zeta))$. Let
$v:\overline\D\to\C^n$ be continuous, holomorphic in $\D$,
with $v(0)=0$. Suppose that for some $R>0$, all $|\zeta|=1$
and all $w\in E_\zeta$,
\[
 w+\lambda v(\zeta)\in D\quad(0\le\lambda\le1),\qquad
 \dd(w+v(\zeta))\ge R .
\]
Then for every $g\in\mathcal O(D)$ the germ of $g$ at $z$ extends
to a holomorphic function $\widetilde g$ on $B(z,R)$ with
$\widetilde g(B(z,R))\subset g(D)$.
\end{lemma}

\begin{proof}
By properness and the assumption on $\partial U$, the set of
pairs $(\zeta,w)$ with $|\zeta|\le1$, $w\in E_\zeta$, is compact.
Since $\psi(0)\notin S'$, the set $\psi^{-1}(S')\cap\overline\D$
is finite. Off this set the inverse branches vary holomorphically
locally, and none can cross $\partial U$. Thus the number of
points in $E_\zeta$ is constant there and positive, since $z\in E_0$.

For a single inverse branch this is the usual continuity
principle for analytic discs. In order to allow for branching
we take a trace. Since $z'\notin S'$, the points of $E_0$ are
distinct and have multiplicity one. Choose a polynomial $P$ with
$P(z)=1$ and $P=0$ on $E_0\setminus\{z\}$. For $|a|<R$ set
\[
 \widetilde g(z+a)=\frac1{2\pi i}\int_{|\zeta|=1}
 \sum_{w\in E_\zeta}P(w)g(w+v(\zeta)+a)\,\frac{d\zeta}{\zeta}.
\]
This expression is holomorphic in $a$. To see that it agrees
with $g(z+a)$ near $a=0$, replace $v$ by $\lambda v$ in the
integral. For $|a|$ sufficiently small the integral is holomorphic
in $\lambda$ in a complex neighborhood of $[0,1]$, by compactness
and the assumption on the segments $w+\lambda v(\zeta)$
over $\partial\D$.

For $|a|$ and $|\lambda|$ small, $w+\lambda v(\zeta)+a\in D$
also for $|\zeta|\le1$, $w\in E_\zeta$. The sum in the integral
is then a single-valued holomorphic function of $\zeta$ off
$\psi^{-1}(S')$. It is locally bounded at the exceptional
points, which are therefore removable. Indeed, the sum is
unchanged by permutations of the branches, and all its arguments
stay in a compact subset of $D$ for small $|a|$ and $|\lambda|$. Cauchy's formula gives
\[
       \sum_{w\in E_0}P(w)g(w+a)=g(z+a).
\]
The same equality for the integral at $\lambda=1$ follows by
analytic continuation in $\lambda$.

Finally, if $b\notin g(D)$, the function $1/(g-b)$ admits the
same continuation. Its product with $\widetilde g-b$ is identically
one on $B(z,R)$ by uniqueness.
\end{proof}

\section{The boundary distances}

We use signed distances, positive on the inside, and denote
the exterior unit normals by $\nu_p$ and $\nu'_{p'}$.
We recall a consequence of Ambrosio, Fusco and Pallara
\cite[Proposition~2.13]{AFP} which will be used twice. If $p\in\partial D$
and $x,y\in\overline B(p,r)$, then
\begin{equation}\label{signed}
 |\dd(y)-\dd(x)+\langle y-x,\nu_p\rangle_{\mathbb R}|
 \le |y-x|\sup_{q\in\partial D\cap\overline B(p,2r)}|\nu_q-\nu_p|.
\end{equation}
Indeed, on a ball the Lipschitz constant of a real Lipschitz
function equals the essential supremum of the norm of its gradient.
Apply this to $\dd(x)+\langle x-p,\nu_p\rangle_{\mathbb R}$,
where the brackets denote the real scalar product.
Almost everywhere $\nabla\dd(x)=-\nu_q$ for a nearest boundary
point $q$ (cf.~\cite[Proposition~1]{NT}), and $|q-p|\le2|x-p|$.
The same estimate holds in $D'$.

\begin{lemma}\label{step}
There are constants $\kappa>1$ and $C>0$ such that, if
$z'=f(z)\notin S'$ is sufficiently near $\partial D'$, there
exists $z_1\in D$, $z'_1=f(z_1)\notin S'$, with
\[
 \dg(z'_1)\ge\kappa\dg(z'),\qquad
 \dd(z_1)\dg(z')\le C\dd(z).
\]
\end{lemma}

Over one arc of the circle the preimages in $U$ are already
at distance at least $m$ from $\partial D$. We seek a holomorphic
displacement vanishing at the center which moves the preimages
over the complementary arc farther into $D$, at a cost of at most
$m/2$ on the first arc (Fig.~\ref{fig:arc}).

\begin{proof}
\emph{Choice of constants.}
Let $I=\{e^{i\theta}:|\theta|\le\pi/3\}$ and set
\[
             H(\zeta)=\frac{\zeta}{8-6\zeta},\qquad c_0=1/26 .
\]
Then $H(0)=0$, $|H|\le1/2$ on $\overline\D$ and, for
$\zeta\in\partial\D\setminus I$,
\begin{equation}\label{arc}
 \re H(\zeta)=\frac{8\re\zeta-6}{100-96\re\zeta}
 \le -c_0 .
\end{equation}
Indeed, the quotient increases with $\re\zeta$ and equals
$-c_0$ at the endpoints of $I$.

\begin{figure}[ht]
\centering
\altfigure{The arc I lies to the right of the chord with real part one half on the unit circle. Its image under H is the long arc on the right of the chord with real part minus one twenty-sixth. The remaining short arc lies entirely to the left of this chord.}{%
\begin{tikzpicture}[font=\small,>=stealth]
\begin{scope}[scale=1.22]
\draw[->,thin] (-1.25,0)--(1.43,0) node[right] {$\re\zeta$};
\draw[->,thin] (0,-1.15)--(0,1.22);
\draw (0,0) circle (1);
\draw[very thick] (60:1) arc (60:-60:1);
\draw[dashed] (60:1)--(-60:1);
\fill (60:1) circle (1.25pt) (-60:1) circle (1.25pt);
\node[above right] at (60:1) {$e^{i\pi/3}$};
\node[right] at (28:1) {$I$};
\node[below left] at (0,0) {$0$};
\end{scope}
\draw[->] (3.15,0)--node[above] {$H$} (4.38,0);
\begin{scope}[shift={(6.65,0)},scale=1.22]
\draw[->,thin] (-1.34,0)--(1.42,0) node[right] {$\re H$};
\draw[->,thin] (-.75,-1.14)--(-.75,1.25);
\draw (0,0) circle (1);
\pgfmathsetmacro{\ang}{acos(-23/26)}
\draw[very thick] (\ang:1) arc (\ang:-\ang:1);
\draw[dashed] (\ang:1)--(-\ang:1);
\fill (\ang:1) circle (1.25pt) (-\ang:1) circle (1.25pt);
\node[right] at (28:1) {$H(I)$};
\node[below right] at (-.75,0) {$0$};
\draw[thin] (\ang:1)--(-1.25,.84) node[left] {$\re H=-c_0$};
\end{scope}
\end{tikzpicture}}
\caption{The arc $I$ and its image are drawn in bold. The
complementary arc is mapped to the left of the dashed chord.}
\label{fig:arc}
\end{figure}
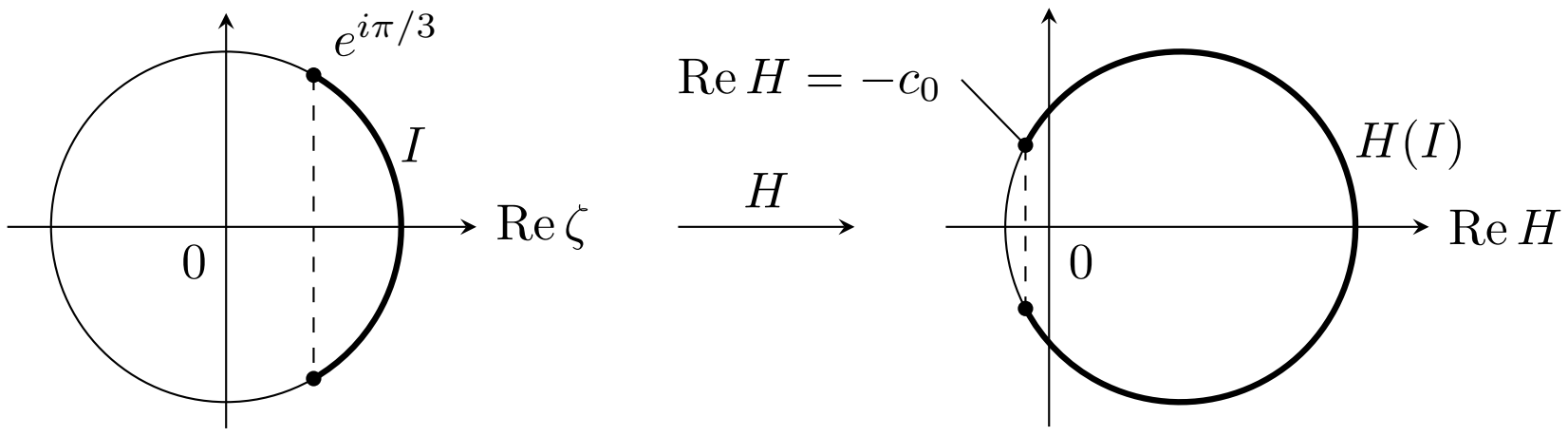

By uniform continuity of the normal choose $r>0$ so that
the supremum in~\eqref{signed} for $B(p,3r)$ is less than
$c_0$ for every $p\in\partial D$. With $r$ fixed, choose
$0<h<1/2$ as in~\eqref{sep}. Neither choice depends on $z$.

\smallskip
\noindent\emph{The disc in $D'$.}
Let $t=\dd(z)$ and $s=\dg(z')$. Choose any nearest boundary
points $p,p'$ to $z,z'$, respectively. Then
$z=p-t\nu_p$ and $z'=p'-s\nu'_{p'}$ by normality of the
minimizing segments. If $s$ is sufficiently small, $t<r$,
since the image of $\{\dd\ge r\}\cap D$ is relatively compact
in $D'$. Hence the polydisc $U$ of~\eqref{sep} lies in $B(p,2r)$.
Consider
\[
       \psi(\zeta)=z'-\tau s\zeta\nu'_{p'},\qquad h/2\le\tau\le h .
\]
The inverse image of $S'$ under $\xi\mapsto z'-s\xi\nu'_{p'}$
is discrete in $\D$, since it omits zero. Thus only finitely many
values of $\tau$ have to be avoided to ensure
$\psi(\partial\D)\cap S'=\varnothing$. By~\eqref{signed} in
$D'$, uniformly for $e^{i\theta}\in I$,
\[
 \dg(\psi(e^{i\theta}))=s+\tau s(\cos\theta+o(1))
                     \ge (1+h/8)s
\]
for small $s$. Indeed the normal oscillation on
$\partial D'\cap B(p',4s)$ tends to zero uniformly in $p'$.
We take $\kappa=1+h/8$.

\smallskip
\noindent\emph{The displacement in $D$.}
By~\eqref{sep}, $U$ and $\psi$ satisfy the separation
assumption of Lemma~\ref{continuation}. In its notation let
\[
 m=\min\{\dd(w):\zeta\in I,\ w\in E_\zeta\},\qquad
 v(\zeta)=m H(\zeta)\nu_p .
\]
The minimum is attained by compactness, and $0<m<2r$.
If $\zeta\in I$, then $\dd(w+\lambda v(\zeta))\ge m/2$ for
$0\le\lambda\le1$. For $\zeta\in\partial\D\setminus I$
the whole segment lies in $B(p,3r)$ since $|v(\zeta)|\le m/2$.
Hence~\eqref{signed} and~\eqref{arc} give
\[
 \dd(w+\lambda v(\zeta))-\dd(w)
 \ge\lambda m(-\re H(\zeta)-c_0|H(\zeta)|)
 \ge c_0\lambda m/2.
\]
Since $c_0\le1/2$, we may use $R=c_0m/2$ on the entire circle.

\smallskip
\noindent\emph{The estimate.}
Applying Lemma~\ref{continuation} to the components of $f$ gives
a continuation $\widetilde f$ to $B(z,R)$ bounded independently
of $z$. If $t<R/2$, then $\widetilde f=f$ on $B(z,t)$.
Taking the limit along $[z,p)$ gives
$\widetilde f(p)\in\partial D'$ by properness. Cauchy's
inequalities on $B(z,R/2)$ now yield
\[
 s\le |\widetilde f(z)-\widetilde f(p)|\le Ct/m .
\]
For $t\ge R/2$ the same inequality follows from boundedness
of $D'$. It remains to let $z_1$ be a point at which the minimum
$m$ is attained. Its image lies on $\psi(I)$ and is a regular value.
\end{proof}

\begin{proof}[Proof of the proposition]
Fix $0<\sigma<1$ so small that Lemma~\ref{step} applies whenever
$\dg(z')<\sigma$, and fix $C\ge1$ in that lemma. Starting with
$z_0=z$, $z'=f(z)\notin S'$, let
$s_i=\dg(f(z_i))$, $t_i=\dd(z_i)$ and assume $s_0<\sigma$.
As long as $s_i<\sigma$ we can choose $z_{i+1}$ with
\[
 s_{i+1}\ge\kappa s_i,\qquad t_{i+1}\le Ct_i/s_i .
\]
Thus there is a first index $j$ for which $s_j\ge\sigma$, and
\[
 j\le1+\frac{\log(\sigma/s_0)}{\log\kappa},\qquad
 t_j\le t_0\prod_{i=0}^{j-1}\frac C{s_i}\le t_0(C/s_0)^j .
\]
The set $f^{-1}(\{w'\in D':\dg(w')\ge\sigma\})$ is compact
in $D$, so $t_j\ge b>0$ independently of $z$. Consequently
\[
 \log(1/t_0)\le\log(1/b)+j\log(C/s_0)
 \le C_1(1+\log(1/s_0))^2 .
\]
This gives~\eqref{distance} for small $\dd(z)$, since
$\dg(f(z))\to0$ as $\dd(z)\to0$ by properness. The constants
are independent of the distance of $f(z)$ to $S'$. The assertion
follows by density of $D\setminus f^{-1}(S')$ in $D$.
\end{proof}

\section{Proof of the theorem}

We return to the real-analytic case and suppose first that $n\ge2$.
We now turn to the second step of the proof of boundary continuity
in~\cite{DF79}. A lower bound for the infinitesimal Kobayashi
metric gives an upper bound for the derivative at the origin
of any analytic disc with prescribed center. In our case the
following weaker assertion will suffice.

\begin{lemma}\label{discs}
There are $C,\alpha>0$ such that for every holomorphic mapping
$\varphi:\D\to D'$ we have
\[
       |\varphi'(0)|\le C\left(\sup_{\zeta\in\D}
                          \dg(\varphi(\zeta))\right)^\alpha .
\]
\end{lemma}

\begin{proof}
By Diederich and Forn{\ae}ss~\cite{DF}, the compact real-analytic
hypersurface $\partial D'$ contains no germ of a complex analytic
curve. Hence, by D'Angelo~\cite{DA} (see
\cite[Theorems~6.5 and~6.6]{DK}), its type is bounded. In
particular, there is an integer $k$ such that no nonsingular
holomorphic curve has order of contact greater than $k$ with
$\partial D'$ at any of its points.

Fix $p'\in\partial D'$ and let $\rho'$ be a real-analytic defining
function in a neighborhood of $\overline B(p',3r)$. For
$w'\in\overline B(p',r)$ and $a=(a_1,\ldots,a_k)\in(\C^n)^k$
put
\[
 \gamma(\zeta)=w'+\sum_{j=1}^k a_j\zeta^j,\qquad
 \rho'(\gamma(\zeta),\overline{\gamma(\zeta)})
 =\sum_{i+j\le k}c_{ij}(w',a)\zeta^i\bar\zeta^j
       +O(|\zeta|^{k+1}).
\]
The $c_{ij}$ are real analytic in $w'$ and $a$. Their common
zero set is contained in $\{a_1=0\}$. Indeed, $c_{00}=0$
implies that $w'\in\partial D'$ and the assertion follows
from the choice of $k$.

Apply the {\L}ojasiewicz inequality, in the form given by
Bierstone and Milman~\cite[Theorem~6.4]{BM}, to
$\sum|c_{ij}|^2$ and $|a_1|^2$ on the compact semialgebraic set
$|w'-p'|\le r$, $|a_j|\le\diam D'$. Their graphs over this
set are compact and subanalytic. We obtain, for some $\beta>0$,
\begin{equation}\label{jets}
          |a_1|^{2\beta}\le C\sum_{i+j\le k}|c_{ij}(w',a)|^2 .
\end{equation}

Take now $w'=\varphi(0)\in B(p',r)$ and let $a_j$ be the
Taylor coefficients of $\varphi$ at zero. By Cauchy's inequalities
for $\varphi-w'$ they satisfy the above bounds. The $c_{ij}$
in~\eqref{jets} are just the Taylor coefficients through order
$k$ of $u=\rho'\circ\varphi$. Put
$\varepsilon=\sup_{\D}\dg\circ\varphi$. We may assume
$\varepsilon<\min(r,1)$. By the Schwarz lemma there is a fixed
$b\in(0,1/2)$ such that $\varphi(b\D)\subset B(p',2r)$.
Thus $|u|\le C\varepsilon$ on $b\D$, by comparison with a
nearest boundary point. The derivatives of $u$ through order
$2k$ are uniformly bounded there by Cauchy's inequalities
for $\varphi$.

Let $\chi\in C^\infty_0(b\D)$ be identically one near zero.
The Gagliardo--Nirenberg inequality~\cite[p.~125, (2.2)]{Nir}
on $\mathbb R^2$, with all three norms taken in $L^\infty$,
gives for $1\le l\le k$
\[
 \|D^l(\chi u)\|_\infty
 \le C\|D^{2k}(\chi u)\|_\infty^{l/(2k)}
       \|\chi u\|_\infty^{1-l/(2k)}
 \le C\varepsilon^{1/2}.
\]
Here $D^l$ denotes the real derivatives of order $l$.
It follows from~\eqref{jets} that
$|\varphi'(0)|^{2\beta}\le C\varepsilon$.
A finite covering of $\partial D'$ gives the assertion for all
sufficiently small $\varepsilon$. For the remaining discs it
follows from Cauchy's inequality.
\end{proof}

We can now finish the proof as in the classical argument of
Henkin and Pinchuk (cf.~\cite[Theorem~3.4]{Range}).
For $z\in D$, $t=\dd(z)$ small and $|X|=1$, apply
Lemma~\ref{discs} to the disc
\[
              \zeta\longmapsto f(z+(t/2)\zeta X).
\]
Since $\dd(z+(t/2)\zeta X)\le3t/2$, we obtain from~\eqref{distance}
\[
       |df_z(X)|\le \frac Ct\exp\left(-c\sqrt{\log(1/t)}\right).
\]
For completeness, the Hardy--Littlewood argument here requires
only the integrability of the right hand side at zero
(cf.~\cite[Proposition~2.1]{Bharali} for the disc). Indeed, for
$p\in\partial D$ and $0<s<t$ sufficiently small,
\[
 |f(p-t\nu_p)-f(p-s\nu_p)|
 \le C\int_0^t e^{-c\sqrt{\log(1/u)}}\frac{du}{u}
 =2C\int_{\sqrt{\log(1/t)}}^\infty v e^{-cv}\,dv .
\]
Thus $f(p-t\nu_p)$ converges uniformly on $\partial D$ as
$t\downarrow0$. Since $(p,t)$ are normal coordinates near
$\partial D$, this gives a continuous extension of $f$ to
$\overline D$. By properness $f(\partial D)\subset\partial D'$.
The theorem now follows from Diederich and
Pinchuk~\cite{DP}, as stated in
\cite[Theorem~8.1(b)]{Survey}.\hfill$\square$

\smallskip
\noindent\textit{Remark.}
For $n=1$, if $\gamma(0)\in\partial D'$ and $\gamma'(0)\ne0$,
then $d(\rho'\circ\gamma)_0\ne0$, since $d\gamma_0$ is invertible
and $d\rho'_{\gamma(0)}\ne0$. Thus $k=1$ suffices in
Lemma~\ref{discs} and the preceding proof gives continuity.
Straightening both real-analytic boundary arcs in local
holomorphic coordinates, we obtain the extension by Schwarz
reflection. The local extensions agree by uniqueness.


\begin{thebibliography}{99}
\bibitem{AFP} L. Ambrosio, N. Fusco and D. Pallara,
\emph{Functions of Bounded Variation and Free Discontinuity Problems},
Oxford Mathematical Monographs, Clarendon Press, Oxford, 2000.
\bibitem{BR} M. S. Baouendi and L. P. Rothschild,
\href{https://doi.org/10.1007/BF01410197}{Germs of CR maps between real analytic hypersurfaces},
Invent. Math. \textbf{93} (1988), 481--500.
\bibitem{Bharali} G. Bharali,
\href{https://arxiv.org/abs/1508.06955}{Complex geodesics, their boundary regularity, and a Hardy--Littlewood-type lemma},
Ann. Acad. Sci. Fenn. Math. \textbf{41} (2016), 253--263.
\bibitem{BM} E. Bierstone and P. D. Milman,
\href{https://www.numdam.org/item/PMIHES_1988__67__5_0/}{Semianalytic and subanalytic sets},
Publ. Math. Inst. Hautes \'Etudes Sci. \textbf{67} (1988), 5--42.
\bibitem{DA} J. P. D'Angelo,
\href{https://doi.org/10.2307/2007015}{Real hypersurfaces, orders of contact, and applications},
Ann. of Math. (2) \textbf{115} (1982), 615--637.
\bibitem{DK} J. P. D'Angelo and J. J. Kohn,
\href{https://library.slmath.org/books/Book37/files/dangelo.pdf}{Subelliptic estimates and finite type},
in \emph{Several Complex Variables}, Math. Sci. Res. Inst. Publ.
\textbf{37}, Cambridge University Press, 1999, 199--232.
\bibitem{DF77} K. Diederich and J. E. Forn{\ae}ss,
Pseudoconvex domains: bounded strictly plurisubharmonic exhaustion functions,
Invent. Math. \textbf{39} (1977), 129--141.
\bibitem{DF} K. Diederich and J. E. Forn{\ae}ss,
\href{https://annals.math.princeton.edu/1978/107-3/p01}{Pseudoconvex domains with real-analytic boundary},
Ann. of Math. (2) \textbf{107} (1978), 371--384.
\bibitem{DF79} K. Diederich and J. E. Forn{\ae}ss,
\href{https://doi.org/10.2307/1971240}{Proper holomorphic maps onto pseudoconvex domains with real-analytic boundary},
Ann. of Math. (2) \textbf{110} (1979), 575--592.
\bibitem{DFext} K. Diederich and J. E. Forn{\ae}ss,
\href{https://doi.org/10.1007/BF01462892}{Proper holomorphic mappings between real-analytic pseudoconvex domains in $\C^n$},
Math. Ann. \textbf{282} (1988), 681--700.
\bibitem{DP2} K. Diederich and S. Pinchuk,
\href{https://doi.org/10.1512/iumj.1995.44.2021}{Proper holomorphic maps in dimension 2 extend},
Indiana Univ. Math. J. \textbf{44} (1995), 1089--1126.
\bibitem{ICM} K. Diederich and S. Pinchuk,
Reflection principle in higher dimensions,
Doc. Math., Extra Vol. ICM Berlin 1998, Vol. II, 703--712.
\bibitem{DP} K. Diederich and S. Pinchuk,
\href{https://doi.org/10.1307/mmj/1049832896}{Regularity of continuous CR maps in arbitrary dimension},
Michigan Math. J. \textbf{51} (2003), 111--140.
\bibitem{Forst} F. Forstneri\v c,
\href{https://users.fmf.uni-lj.si/forstneric/papers/1993Math.Notes.pdf}{Proper holomorphic mappings: a survey},
in \emph{Several Complex Variables}, Math. Notes \textbf{38},
Princeton University Press, 1993, 297--363.
\bibitem{GR} R. C. Gunning and H. Rossi,
\emph{Analytic Functions of Several Complex Variables},
Prentice-Hall, Englewood Cliffs, NJ, 1965.
\bibitem{NT} N. Nikolov and P. J. Thomas,
\href{https://doi.org/10.1007/s12220-025-02064-7}{Boundary regularity for the distance functions, and the eikonal equation},
J. Geom. Anal. \textbf{35} (2025), article 230.
\bibitem{Nir} L. Nirenberg,
\href{https://www.numdam.org/item/ASNSP_1959_3_13_2_115_0/}{On elliptic partial differential equations},
Ann. Scuola Norm. Sup. Pisa Cl. Sci. (3) \textbf{13} (1959), 115--162.
\bibitem{PS} S. Pinchuk and R. Shafikov,
\href{https://doi.org/10.1090/proc/12529}{Critical sets of proper holomorphic mappings},
Proc. Amer. Math. Soc. \textbf{143} (2015), 4335--4345.
\bibitem{Survey} S. Pinchuk, R. Shafikov and A. Sukhov,
\href{https://arxiv.org/abs/1703.07243}{Some aspects of holomorphic mappings: a survey},
Proc. Steklov Inst. Math. \textbf{298} (2017), 212--247. See also arXiv:1703.07243, Section~8.
\bibitem{Range} R. M. Range,
\href{https://msp.org/pjm/1978/78-1/pjm-v78-n1-p16-s.pdf}{The Carath\'eodory metric and holomorphic maps on a class of weakly pseudoconvex domains},
Pacific J. Math. \textbf{78} (1978), 173--189.
\bibitem{Sh} R. Shafikov,
\href{https://doi.org/10.1007/s002090100355}{On boundary regularity of proper holomorphic mappings},
Math. Z. \textbf{242} (2002), 517--528.
\end{thebibliography}
\end{document}